\documentclass{amsart}
\usepackage{amsmath}
\usepackage{amssymb}
\usepackage{amsthm}
\usepackage{enumerate}
\usepackage[dvips]{graphicx}
\usepackage{float, pict2e, bxeepic}
\usepackage{bm}
\usepackage[usenames,dvipsnames]{xcolor}

\usepackage{capt-of}
\usepackage{tikz}
\usetikzlibrary{patterns}
\usetikzlibrary{decorations.markings}
\usepackage{multirow}
\usepackage{array}

\newtheorem{theorem}{Theorem}
\newtheorem{prop}[theorem]{Proposition}
\newtheorem{lemma}[theorem]{Lemma}
\newtheorem{rem}[theorem]{Remark}
\newtheorem{exmp}[theorem]{Example}

\newtheorem{prob}[theorem]{Problem}

\begin{document}
\title[Hadamard designs and binary simplex codes]{Hadamard designs obtained from binary simplex codes by hyperplane replacement}
\author{Mark Pankov}
\address{Faculty of Mathematics and Computer Science, 
University of Warmia and Mazury, S{\l}oneczna 54, 10-710 Olsztyn, Poland}
\email{mp@markpankovmath.org}

\begin{abstract}
The projective space ${\rm PG}(k-1,2)$ can be considered as a symmetric $(2^k-1, 2^{k-1}-1,2^{k-2}-1)$-design
whose blocks are the hyperplanes. Its complement is isomorphic to the symmetric $(2^k-1,2^{k-1},2^{k-2})$-design 
whose set of points is $\{1,\dots,2^k-1\}$ and whose blocks are the supports of non-zero vectors (codewords)  of a binary simplex code of dimension $k$.
For every $k\ge 4$ we construct a  symmetric $(2^k-1,2^{k-1},2^{k-2})$-design whose blocks are the supports of vectors belonging to
the disjoint union of a $k$-dimensional binary simplex code with a hyperplane removed 
and the set of non-zero vectors of a hyperplane in another suitably chosen binary simplex code of dimension $k$.
We also examine some geometric properties of its dual.
\end{abstract}

\maketitle

\section{Introduction}
Consider the simple graph $\Gamma$ whose vertices are the vectors of ${\mathbb F}^{2^k-1}_2$ for $k\ge 3$ having Hamming weight $2^{k-1}$
and two such vectors are connected by an edge in the graph if and only if the Hamming distance between them 
(the Hamming weight of their sum) is $2^{k-1}$. 
This is the collinearity graph of the point-line geometry related to binary simplex codes of dimension $k$, see \cite{PPZ1}.
Some results on geometries of (not necessarily binary) simplex codes, 
in particular those concerning the collinearity graphs of these geometries, can be found in \cite{KPP,KP1,KP2,KPT,S,T}.

By the version of Fisher's inequality given in \cite{MM}, every clique of the graph $\Gamma$ contains at most $2^k-1$ vertices.
If a clique of $\Gamma$ contains precisely $2^k-1$ vertices, namely vectors of Hamming weight $2^{k-1}$, then
the supports of these vectors are the blocks of a symmetric $(2^k-1,2^{k-1},2^{k-2})$-design.

The simplest example of such a clique is the set of all non-zero vectors (codewords) of a binary simplex code of dimension $k$.
The corresponding symmetric $(2^k-1,2^{k-1},2^{k-2})$-design is isomorphic to the design whose points are the non-zero vectors of ${\mathbb F}^k_2$
and whose blocks are the complements of hyperplanes.
For $k=3$ this is the unique design with such parameters up to isomorphism.

All symmetric $(15,8,4)$-designs (the case $k=4$) are known. 
One of them (different from the one described above) can be obtained by replacing a hyperplane in a binary simplex code with a $3$-dimensional subspace
intersecting this code only at zero.
In other words, the corresponding clique of $\Gamma$ is 
the disjoint union of a $4$-dimensional binary simplex code with a hyperplane removed 
and the set of non-zero vectors of a hyperplane in another suitably chosen binary simplex code of dimension $4$,
see \cite[Section 5]{PPZ-d1}.

In this paper, we construct a symmetric $(2^k-1,2^{k-1},2^{k-2})$-design with an analogous property for every $k\ge 4$. 
Some geometric properties of its dual concerning central blocks in the sense of \cite{PPZ-d1} will be given in the second part of the paper (Section 4).

\section{Hadamard design related to binary simplex codes}
Recall that  a {\it symmetric $(v,k,\lambda)$-design} ($1<k<v-1$ and $\lambda>0$)
is  a pair ${\mathcal D}= (P ,{\mathcal B})$, 
where $P$ is a set whose elements are called {\it points}
and ${\mathcal B}$ is a family of subsets of $P$ called {\it blocks} such that 
the following conditions are satisfied:
\begin{enumerate}
\item[(1)] $|P|=|{\mathcal B}|=v$,
\item[(2)] every block consists of $k$ points,
\item[(3)] for any two distinct points there are precisely $\lambda$ blocks containing both of them.
\end{enumerate}
We will use the fact that the third condition can be replaced by the following:
\begin{enumerate}
\item[(4)] the intersection of any two distinct blocks contains precisely $\lambda$ points.
\end{enumerate}
In other words, if (1) and (2) hold, then  (3) and (4) are equivalent (see, for example, \cite[p. 299]{LM}).

If ${\mathcal D}= (P ,{\mathcal B})$ is a symmetric $(v,k,\lambda)$-design
and ${\mathcal B}^c=\{P\setminus B\}_{B\in {\mathcal B}}$, then ${\mathcal D}^c= (P ,{\mathcal B}^c)$ is a symmetric $(v,v-k,v-2k+\lambda)$-design.
This design is known as the {\it complement} of ${\mathcal D}$. 
For an integer $m \ge 2$ symmetric $(4m-1,2m-1,m-1)$-designs and their complements, $(4m-1,2m,m)$-designs, 
are known as {\it Hadamard} designs. Our focus will be on the second type.

Consider the $n$-dimensional vector space ${\mathbb F}^n_2$ over the two-element field ${\mathbb F}_2$.
The vectors 
$${\bf e}_1=(1,0,\dots,0),\dots,{\bf e}_n=(0,\dots,0,1)$$
form the standard basis of ${\mathbb F}^n_2$.
Every vector 
$${\bf x}=(x_1,\dots,x_n)=x_1{\bf e}_1+\dots+x_n{\bf e}_n\in {\mathbb F}^n_2$$
is completely determined by the {\it support} $\mathrm{supp}({\bf x})$
(the set of all $i\in \{1,\dots,n\}$ such that the $i$-th coordinate $x_i$ is non-zero). 
Recall that $|\mathrm{supp}({\bf x})|$ is called the {\it Hamming weight} of ${\bf x}$ and
the {\it Hamming distance} between ${\bf x},{\bf y}\in {\mathbb F}^n_2$ is the Hamming weight of ${\bf x}+{\bf y}$
(as ${\bf x}+{\bf y}={\bf x}-{\bf y}$).
The vector of ${\mathbb F}^n_2$ with support $I$ will be denoted by ${\bf e}_I$.
For any ${\bf e}_I,{\bf e}_J\in {\mathbb F}^n_2$ we have 
$${\bf e}_I+{\bf e}_J={\bf e}_{I\triangle J},$$
where $\triangle$ is the symmetric difference of sets.
In particular, the Hamming distance between two vectors with Hamming weight $2m$ is $2m$ 
if and only if the intersection of their supports consists of $m$ elements. 

If mutually distinct vectors ${\bf e}_{B_1},\dots,{\bf e}_{B_{4m-1}}\in {\mathbb F}^{4m-1}_2$ have Hamming weight $2m$
and the Hamming distance between any distinct ${\bf e}_{B_i}, {\bf e}_{B_j}$  is also $2m$,
then the supports $B_1,\dots,B_{4m-1}$ are the blocks of a symmetric $(4m-1,2m,m)$-design
whose set of points is $\{1,\dots, 4m-1\}$. 
Conversely, if ${\mathcal D}=(P ,{\mathcal B})$ is a symmetric $(4m-1,2m,m)$-design with $P=\{1,\dots,4m-1\}$ and 
${\mathcal B}=\{B_1,\dots,B_{4m-1}\}$, then the vectors ${\bf e}_{B_1},\dots,{\bf e}_{B_{4m-1}}$
satisfy the above conditions.

\begin{exmp}\label{exmp1}{\rm
By \cite[Section 1.8]{HP}, a {\it binary simplex code of dimension} $k$ is a $k$-dimensional subspace of ${\mathbb F}^{2^k-1}_2$
with the following property: if $M$ is a $[k\times(2^k-1)]$-matrix whose rows form a basis of the subspace,
then the columns of $M$ are non-zero and mutually distinct.
Equivalently, this is a subspace of ${\mathbb F}^{2^k-1}_2$
that is maximal with respect to the property that all non-zero vectors have Hamming weight $2^{k-1}$.
Such a subspace contains precisely $2^k-1$ non-zero vectors (as the dimension is $k$). 
If $k\ge 3$, then the supports of these vectors form the set of blocks of a symmetric $(2^k-1,2^{k-1},2^{k-2})$-design
(these supports  are $2^{k-1}$-element subsets of a $(2^k-1)$-element set and their mutual  intersections are $2^{k-2}$-element subsets).
This design is isomorphic to the well-known design whose points are non-zero vectors of ${\mathbb F}^k_2$
and whose blocks are the complements of hyperplanes of ${\mathbb F}^k_2$ \cite[Proposition 1]{PPZ-d1}.
Note that there is a unique (up to isomorphism) symmetric $(7,4,2)$-design (the case $k=3$).
}\end{exmp}

\begin{exmp}\label{exmp2}{\rm
By \cite{Nandi}, there are precisely five non-isomorphic symmetric $(15,7,3)$-designs 
(they are presented, for example, in \cite[Table 1.23, p. 11]{CD}). 
Consequently, the same holds for  the complementary symmetric $(15,8,4)$-designs (the case $k=4$);
we refer to \cite{PPZ-d1,PPZ-d2} for a geometric interpretation of these designs and the description of their automorphism groups.
The design of non-zero vectors and the hyperplane complements is described in the previous example.
By \cite[Section 5]{PPZ-d1}, 
for a specific one of the remaining four designs (on the point set $\{1,\dots,15\}$)
the set of vectors ${\bf e}_{B_1},\dots,{\bf e}_{B_{15}}$ (corresponding to the blocks $B_1,\dots, B_{15}$)
is the disjoint union of  a $4$-dimensional binary simplex code with a hyperplane removed
and the set of all non-zero vectors of a hyperplane in another suitably chosen binary simplex code of dimension $4$.
}\end{exmp}

\begin{theorem}\label{th1}
For every integer $k\ge 4$ there is a symmetric $(2^k-1,2^{k-1},2^{k-2})$-design  ${\mathcal D}= (P,{\mathcal B})$
with $P=\{1,\dots,2^k-1\}$ such that $\{{\bf e}_B\}_{B\in {\mathcal B}}$ is 
the disjoint union of a $k$-dimensional binary simplex code with a hyperplane removed 
and the set of all non-zero vectors of a hyperplane in another suitably chosen binary simplex code of dimension $k$.
\end{theorem}

\begin{rem}{\rm
If ${\mathcal D}= (P ,{\mathcal B})$ is a symmetric $(v,k,\lambda)$-design such that
$$P=\{p_1,\dots,p_v\}\;\mbox{ and }\;{\mathcal B}=\{B_1,\dots, B_v\},$$
then the {\it incidence matrix} of ${\mathcal D}$ is the $(v\times v)$-matrix $[m_{ij}]$
such that $m_{ij}=1$ if $p_i\in B_j$ and $m_{ij}=0$ otherwise. 
For a prime power $q$ the $q$-{\it rank} of ${\mathcal D}$ is the rank of its incidence matrix over the $q$-element field. 
Some results on $q$-ranks of Hadamard designs can be found  in  \cite{HM-rank}.
The $2$-rank of a symmetric $(4m-1,2m,m)$-design is at most $2m-1$ if $m$ is even.
For the symmetric $(2^k-1,2^{k-1},2^{k-2})$-design described in Theorem \ref{th1} the $2$-rank is $2k-1$;
we have $m=2^{k-2}$ and $2k-1\le 2^{k-1}-1=2m-1$, where equality holds if and only if $k=4$.
}\end{rem}

\section{Proof of Theorem \ref{th1}}
Let $k\ge 3$ be an integer and let $m=2^{k-2}$.
Then $2^k-1=4m-1$ and $2^{k-1}-1=2m-1$. Consider the vector space ${\mathbb F}^{2m-1}_2$ with the standard numeration of coordinates 
(every vector is $(x_1,\dots,x_{2m-1})$) and the vector space ${\mathbb F}^{4m-1}_2$ whose vectors are written as 
$$(x_0,x_{-1},x_1,\dots,x_{-(2m-1)},x_{2m-1}).$$
For every subspace $U\subset {\mathbb F}^{2m-1}_2$ denote by $\overline{U}$ the subspace of ${\mathbb F}^{4m-1}_2$
whose non-zero vectors are all ${\bf e}_{\{\pm i_1,\dots,\pm i_t\}}$ such that ${\bf e}_{\{i_1,\dots, i_t\}}$ is a non-zero vector of $U$.
It is clear that $\dim \overline{U}=\dim U$.

\begin{prop}\label{prop1}
For every integer $k\ge 3$ there are $k$-dimensional binary simplex codes $S_k$ and $S'_k$
such that $S_k\cap S'_k=0$.
\end{prop}

\begin{proof} 
We prove the statement by induction on $k$. 

(1) Consider the quadratic form 
$$Q({\bf x})=\sum_{i<j}x_ix_j\;\mbox{ with }\;{\bf x}=(x_1,\dots,x_7)$$
on the hyperplane $H\subset {\mathbb F}^7_2$ defined by the equation $x_1+\dots+x_7=0$
(here we use the standard numeration of coordinates).
This is a (non-degenerate) hyperbolic form of Witt index $3$. 

Note that the hyperplane $H$ is formed by all vectors with even Hamming weight. 
A non-zero vector of $H$ is singular for $Q$ if and only if the number of $2$-element subsets in its support is even, or equivalently, 
the Hamming weight is $4$. Therefore, the $3$-dimensional binary simplex codes are precisely the maximal totally singular subspaces of $Q$.
This implies the existence of two such simplex codes with zero intersection
(as for every non-degenerate quadratic form there is a pair of maximal totally singular subspaces with this property).

(2) Suppose now that $k\ge 4$
and $S_{k-1},S'_{k-1}\subset {\mathbb F}^{2m-1}_2$ are binary simplex codes of dimension $k-1$ such that $S_{k-1}\cap S'_{k-1}=0$.
Let $S_k$ be the subspace of ${\mathbb F}^{4m-1}_2$ spanned by $\overline{S}_{k-1}$ and the vector
$${\bf s}_0={\bf e}_{\{0,1,\dots, 2m-1\}}.$$
Let also $S'_k$ be the subspace of ${\mathbb F}^{4m-1}_2$ spanned by $\overline{S'}_{k-1}$ and the vector
$${\bf s}'_0={\bf e}_{\{0,-1,2,\dots, 2m-1\}}.$$
These subspaces are $k$-dimensional. 

The Hamming weight of ${\bf s}_0$ and ${\bf s}'_0$ is $2m$.
The same holds for every non-zero vector of $\overline{S}_{k-1}\cup \overline{S'}_{k-1}$ 
as every non-zero vector of  $S_{k-1}\cup S'_{k-1}$ has Hamming weight $m$. 
For every non-zero ${\bf s}\in\overline{S}_{k-1}$ the intersection of 
$$\sup({\bf s})=\{\pm i_1,\dots, \pm i_m\}\;\mbox{ and }\;\sup({\bf s}_0)=\{0, 1,\dots, 2m-1\}$$
is an $m$-element set,
which implies that the Hamming weight of ${\bf s}_0+{\bf s}$ is $2m$. Therefore,  $S_k$ is a binary simplex code of dimension $k$.
Similarly, for every non-zero ${\bf s}'\in\overline{S'}_{k-1}$ the intersection of 
$$\sup({\bf s}')=\{\pm j_1,\dots, \pm j_m\}\;\mbox{ and }\;\sup({\bf s}'_0)=\{0, -1,2,\dots, 2m-1\}$$
is an $m$-element set and, consequently, $S'_k$ is a binary simplex code of dimension $k$.

Note that 
$$\overline{S}_{k-1}\cap \overline{S'}_{k-1}=0.$$
Also, the vectors ${\bf s}_0$ and ${\bf s}'_0$ are distinct and do not belong to $\overline{S}_{k-1}\cup \overline{S'}_{k-1}$. 
Therefore, we need to show that ${\bf s}_0+{\bf s}\ne {\bf s}'_0+{\bf s}'$ for any ${\bf s}\in \overline{S}_{k-1}$
and ${\bf s}'\in \overline{S'}_{k-1}$ such that at least one of ${\bf s},{\bf s}'$ is non-zero. This guarantees that $S_k\cap S'_k=0$.

If one of the vectors ${\bf s},{\bf s}'$ is zero,
then $\sup({\bf s})\triangle \sup({\bf s}')$ is the support of the other vector
 and consists of $2m\ge 8$ elements. 
If both vectors are non-zero, then $\sup({\bf s})\triangle \sup({\bf s}')$ 
is the union of a (non-zero) even number of pairs $\{\pm i\}$. 
For each of these cases,
$\sup({\bf s})\triangle \sup({\bf s}')$  contains at least four elements.
This implies the existence of  $i\in \{2,\dots,2m-1\}$ which belongs to the support of one of ${\bf s},{\bf s}'$ and does not belong to
the support of the other. 
Then $i$ belongs to the support of precisely one of the vectors ${\bf s}_0+{\bf s}, {\bf s}'_0+{\bf s}'$ and, consequently, ${\bf s}_0+{\bf s}\ne {\bf s}'_0+{\bf s}'$.
\end{proof}

Suppose now that $k\ge 4$. By Proposition \ref{prop1}, 
there are $(k-1)$-dimensional binary simplex codes $S_{k-1},S'_{k-1}\subset {\mathbb F}^{2m-1}_2$
such that $S_{k-1}\cap S'_{k-1}=0$.
Let  $X=\overline{S}_{k-1}$ and let $S$ be the $k$-dimensional binary simplex code spanned by $Y=\overline{S'}_{k-1}$ and the vector 
$${\bf s}_0={\bf e}_{\{0,1,\dots, 2m-1\}},$$
see the proof of Proposition \ref{prop1}. 
Then $S\cap X=0$.

For every non-zero ${\bf x}\in X$ the intersection of 
$$\sup({\bf x})=\{\pm i_1,\dots, \pm i_m\}\;\mbox{ and }\;\sup({\bf s}_0)=\{0, 1,\dots, 2m-1\}$$
is an $m$-element set and, consequently, the Hamming distance between ${\bf x}$ and ${\bf s}_0$ is $2m$.

Let ${\bf s}$ be a vector belonging to $S\setminus Y$ and distinct from ${\bf s}_0$.
It is the sum of ${\bf s}_0$ and a non-zero vector ${\bf y}\in Y$.
Since $$\sup({\bf y})=\{\pm j_1,\dots,\pm j_m\},$$
the support of ${\bf s}={\bf s}_0+{\bf y}$ is obtained from $\sup({\bf s}_0)=\{0,1,\dots, 2m-1\}$ 
by replacing $j_1,\dots,j_m$ with $-j_1,\dots,-j_m$. 
In other words, $\sup({\bf s})$ contains $0$ and precisely one of $\pm i$ for each $i\in \{1,\dots,2m-1\}$.
Then  for every non-zero ${\bf x}\in X$ the intersection of 
$$\sup({\bf x})=\{\pm i_1,\dots, \pm i_m\}$$
and $\sup({\bf s})$ is an $m$-element set, which implies that 
the Hamming distance between ${\bf x}$ and ${\bf s}$ is $2m$.

So, $(S\setminus Y)\cup X$ contains precisely $2^k-1$ non-zero vectors.
The Hamming weight of each of these vectors is $2^{k-1}$ and the Hamming distance between any two distinct vectors  is the same.
Note that $X$ is a hyperplane in a binary simplex code of dimension $k$
(as such codes are characterized as the subspaces of ${\mathbb F}^{2^k-1}_2$  
maximal with respect to the property that all non-zero vectors have Hamming weight $2^{k-1}$).
This completes the proof of Theorem \ref{th1}.

\section{Central blocks}
Let  ${\mathcal D}=(P,{\mathcal B})$ be a symmetric $(4m-1,2m,m)$-design. 
As above, we consider the blocks of ${\mathcal D}$ as the supports of vectors of ${\mathbb F}^{4m-1}_2$.

If there are blocks $B,B',B''\in {\mathcal B}$ such that $B''=B\triangle B'$, then 
${\bf e}_{B''}={\bf e}_B+{\bf e}_{B'}$ and ${\bf e}_B,{\bf e}_{B'},{\bf e}_{B''}$ form a line in the projective space ${\rm PG}(4m-2,2)$.
In this case, we will say that $B,B',B''$ form a {\it line} in ${\mathcal B}$. 

Following \cite{PPZ-d1}, $B\in {\mathcal B}$ is a {\it central block} of the design ${\mathcal D}$ if for every block $B'\in {\mathcal B}$
distinct from $B$ there is a block $B''\in {\mathcal B}$ such that $B,B',B''$ form a line. 
The existence of a central block implies that $m$ is even and ${\mathcal D}$ is the sum of two symmetric $(2m-1,m,m/2)$-designs,
see \cite[Proposition 3]{PPZ-d1} for the details.

For every $p\in P$ denote by ${\mathcal B}_p$ the set of blocks containing $p$.
The pair  $${\mathcal D}^*=({\mathcal B}, \{{\mathcal B}_p\}_{p\in P})$$
is a symmetric $(4m-1,2m,m)$-design called {\it dual} to ${\mathcal D}$.  
We can assume that the points of ${\mathcal D}^*$ are the vectors ${\bf e}_B$ with $B\in {\mathcal B}$.
Then for every $p\in P$ the block ${\mathcal B}_p$ consists of all such ${\bf e}_B$ whose $p$-coordinate is non-zero,
in other words, all ${\bf e}_B$ which are not contained in the hyperplane $x_p=0$.

\begin{lemma}\label{lemma-line}
For pairwise distinct $p,p',p''\in P$ the blocks ${\mathcal B}_p,{\mathcal B}_{p'},{\mathcal B}_{p''}$
form a line if and only if there is no $B\in {\mathcal B}$ containing $p,p',p''$.
\end{lemma}

\begin{proof}
Since ${\mathcal B}_p,{\mathcal B}_{p'},{\mathcal B}_{p''}$ are $2m$-element sets 
and their mutual intersections are $m$-element sets,  we have 
$$
{\mathcal B}_{p''}={\mathcal B}_p\triangle {\mathcal B}_{p'}\;\Longleftrightarrow\;
{\mathcal B}_{p}\cap {\mathcal B}_{p'}\cap {\mathcal B}_{p''}=\emptyset.$$
The second condition is satisfied if and only if there is no $B\in {\mathcal B}$ containing $p,p',p''$.
\end{proof}

\begin{exmp}{\rm
Suppose that ${\mathcal D}$ is the symmetric $(2^k-1,2^{k-1},2^{k-2})$-design ($k\ge 3$) whose blocks are the supports of non-zero vectors of 
a binary simplex code of dimension $k$. 
Then every block of ${\mathcal D}$ is central and ${\mathcal B}$ together with all lines formed by the blocks of ${\mathcal D}$
is the projective space ${\rm PG}(k-1,2)$. 
Since this design is self-dual, the same holds for the dual design ${\mathcal D}^*$.
}\end{exmp}

Let $m=2^{k-2}$ with $k\ge 4$. Then $4m-1=2^k-1$ and $2m-1=2^{k-1}-1$. 
As in the previous section, we consider ${\mathbb F}^{2m-1}_2$ with the standard numeration of coordinates 
and ${\mathbb F}^{4m-1}_2$ whose coordinates are numerated by $0,\pm 1,\dots,\pm(2m-1)$.
We take $(k-1)$-dimensional binary simplex codes $S_{k-1},S'_{k-1}\subset {\mathbb F}^{2m-1}_2$
with zero intersection and set
$$X=\overline{S}_{k-1},\; Y=\overline{S'}_{k-1}.$$
Let $S$ be the $k$-dimensional binary simplex code spanned by $Y$ and the vector $${\bf s}_0={\bf e}_{\{0,1,\dots,2m-1\}}.$$
From now on, we assume that ${\mathcal D}$ is the symmetric $(2^k-1,2^{k-1},2^{k-2})$-design 
whose blocks are the supports of non-zero vectors of $(S\setminus Y)\cup X$.
This design does not contain a central block. 

\begin{rem}{\rm
By \cite{PPZ-d1},
four of the five symmetric $(15,8,4)$-designs, namely all except the design described above with $k=4$, contain central blocks.
}\end{rem}

Consider the dual design ${\mathcal D}^*$.
We have ${\mathcal B}_0=S\setminus Y$
(as the hyperplane $x_0=0$ contains $X\cup Y$ and does not contain ${\bf s}_0$).

\begin{prop}\label{prop2}
${\mathcal B}_0$ is a central block of ${\mathcal D}^*$.
\end{prop}

\begin{proof}
Every vector of ${\mathcal B}_0=S\setminus Y$ is  ${\bf s}_0$ or the sum of  ${\bf s}_0$ and a non-zero vector ${\bf e}_{\{\pm i_1,\dots, \pm i_m\}}\in Y$.
So, if ${\bf e}_B\in {\mathcal B}_0$, then $B$ contains precisely one of $\pm i$ for every $i\in \{1,\dots, 2m-1\}$.
This implies that for every $p\in P\setminus\{0\}$
$${\mathcal B}_0\cap {\mathcal B}_p\cap {\mathcal B}_{-p}=\emptyset$$
or, equivalently, ${\mathcal B}_0,{\mathcal B}_p, {\mathcal B}_{-p}$ form a line.
\end{proof}

\begin{rem}{\rm
Since ${\mathcal D}$ does not contain a central block and there is a central block in ${\mathcal D}^*$,
the design ${\mathcal D}$ is not self-dual. 
}\end{rem}

If $k=4$, then ${\mathcal B}_0$ is the unique central block of ${\mathcal D}^*$
and every line formed by blocks of ${\mathcal D}^*$ passes through it (this follows from the description of 
the five symmetric $(15,8,4)$-designs given in \cite{PPZ-d1}).
We want to study the situation in the general case.

Let ${\mathcal D}_{k-1}$ and ${\mathcal D}'_{k-1}$ be
the symmetric $(2^{k-1}-1,2^{k-2},2^{k-3})$-designs whose blocks are the supports of non-zero vectors of $S_{k-1}$ and $S'_{k-1}$, respectively.
The blocks of the dual designs ${\mathcal D}^*_{k-1}$ and ${\mathcal D}'^*_{k-1}$ are identified with the elements of $\{1,\dots,2m-1\}$.
By Lemma \ref{lemma-line}, three pairwise distinct elements of this set form a line in the set of blocks of ${\mathcal D}^*_{k-1}$ or ${\mathcal D}'^*_{k-1}$
if and only if they are not contained in a block of ${\mathcal D}_{k-1}$ or ${\mathcal D}'_{k-1}$, respectively. 
In this way, we obtain two $(k-2)$-dimensional projective spaces ${\mathcal P}$ and ${\mathcal P}'$
whose points are the elements of  $\{1,\dots,2m-1\}$ and whose lines are defined by triples of blocks of ${\mathcal D}^*_{k-1}$ or ${\mathcal D}'^*_{k-1}$,
respectively.

\begin{exmp}\label{exmp-k3}{\rm
Let us take the $3$-dimensional binary simplex code $S_3\subset {\mathbb F}^7_2$ spanned by the vectors
$${\bf x}_1={\bf e}_{\{1,2,3,4\}},\;{\bf x}_2={\bf e}_{\{3,4,5,6\}},\;{\bf x}_3={\bf e}_{\{2,3,6,7\}}.$$
The remaining four non-zero vectors of $S_3$ are
$${\bf x}_1+{\bf x}_2={\bf e}_{\{1,2,5,6\}},\;
{\bf x}_1+{\bf x}_3={\bf e}_{\{1,4,6,7\}},\;
{\bf x}_2+{\bf x}_3={\bf e}_{\{2,4,5,7\}},$$
$${\bf x}_1+{\bf x}_2+{\bf x}_3={\bf e}_{\{1,3,5,7\}}.$$
The second binary simplex code of dimension $3$ is  $S'_3\subset {\mathbb F}^7_2$ spanned by the vectors
$${\bf y}_1={\bf e}_{\{1,2,6,7\}},\;{\bf y}_2={\bf e}_{\{1,2,3,5\}},\;{\bf y}_3={\bf e}_{\{2,4,5,6\}}.$$
The remaining four non-zero vectors of $S'_3$ are
$${\bf y}_1+{\bf y}_2={\bf e}_{\{3,5,6,7\}},\;{\bf y}_1+{\bf y}_3={\bf e}_{\{1,4,5,7\}},\;{\bf y}_2+{\bf y}_3={\bf e}_{\{1,3,4,6\}},$$
$${\bf y}_1+{\bf y}_2+{\bf y}_3={\bf e}_{\{2,3,4,7\}}.$$
We have $S_3\cap S'_3=0$. 
In this case, ${\mathcal P}$ and ${\mathcal P}'$ are the Fano planes presented on Fig. \ref{fano}(a) and \ref{fano}(b), respectively.
Note that no line of $\mathcal{P}$ is a line of $\mathcal{P}'$.
}\end{exmp}
\begin{center}
\begin{tikzpicture}[scale=0.5]
\draw[thick,line width=1pt] (90:4cm) -- (210:4cm) -- (330:4cm) -- cycle;
\draw[thick,line width=1pt] (90:4cm) -- (270:2cm);
\draw[thick,line width=1pt] (330:4cm) -- (150:2cm);
\draw[thick,line width=1pt] (210:4cm) -- (30:2cm);
\draw[thick,line width=1pt] (0,0) circle (2cm);

\draw[fill=black] (90:4cm) circle (3pt);
\draw[fill=black] (210:4cm) circle (3pt);
\draw[fill=black] (330:4cm) circle (3pt);
\draw[fill=black] (150:2cm) circle (3pt);
\draw[fill=black] (30:2cm) circle (3pt);
\draw[fill=black] (270:2cm) circle (3pt);
\draw[fill=black] (0,0) circle (3pt);

\node at (0,4.4cm) {$1$};
\node at (-3.9cm,-2.5cm) {$2$};
\node at (3.9cm,-2.5cm) {$3$};
\node at (0.42cm,0.75cm) {$4$};
\node at (-2.4cm,1.3cm) {$7$};
\node at (2.4cm,1.3cm) {$6$};
\node at (0,-2.6cm) {$5$};
\node at (0,-3.6cm) {(a)};
\end{tikzpicture}
\hspace{1.8cm}
\begin{tikzpicture}[scale=0.5]
\draw[thick,line width=1pt] (90:4cm) -- (210:4cm) -- (330:4cm) -- cycle;
\draw[thick,line width=1pt] (90:4cm) -- (270:2cm);
\draw[thick,line width=1pt] (330:4cm) -- (150:2cm);
\draw[thick,line width=1pt] (210:4cm) -- (30:2cm);
\draw[thick,line width=1pt] (0,0) circle (2cm);

\draw[fill=black] (90:4cm) circle (3pt);
\draw[fill=black] (210:4cm) circle (3pt);
\draw[fill=black] (330:4cm) circle (3pt);
\draw[fill=black] (150:2cm) circle (3pt);
\draw[fill=black] (30:2cm) circle (3pt);
\draw[fill=black] (270:2cm) circle (3pt);
\draw[fill=black] (0,0) circle (3pt);

\node at (0,4.4cm) {$1$};
\node at (-3.9cm,-2.5cm) {$2$};
\node at (3.9cm,-2.5cm) {$3$};
\node at (0.42cm,0.75cm) {$5$};
\node at (-2.4cm,1.3cm) {$4$};
\node at (2.4cm,1.3cm) {$7$};
\node at (0,-2.6cm) {$6$};
\node at (0,-3.6cm) {(b)};
\end{tikzpicture}

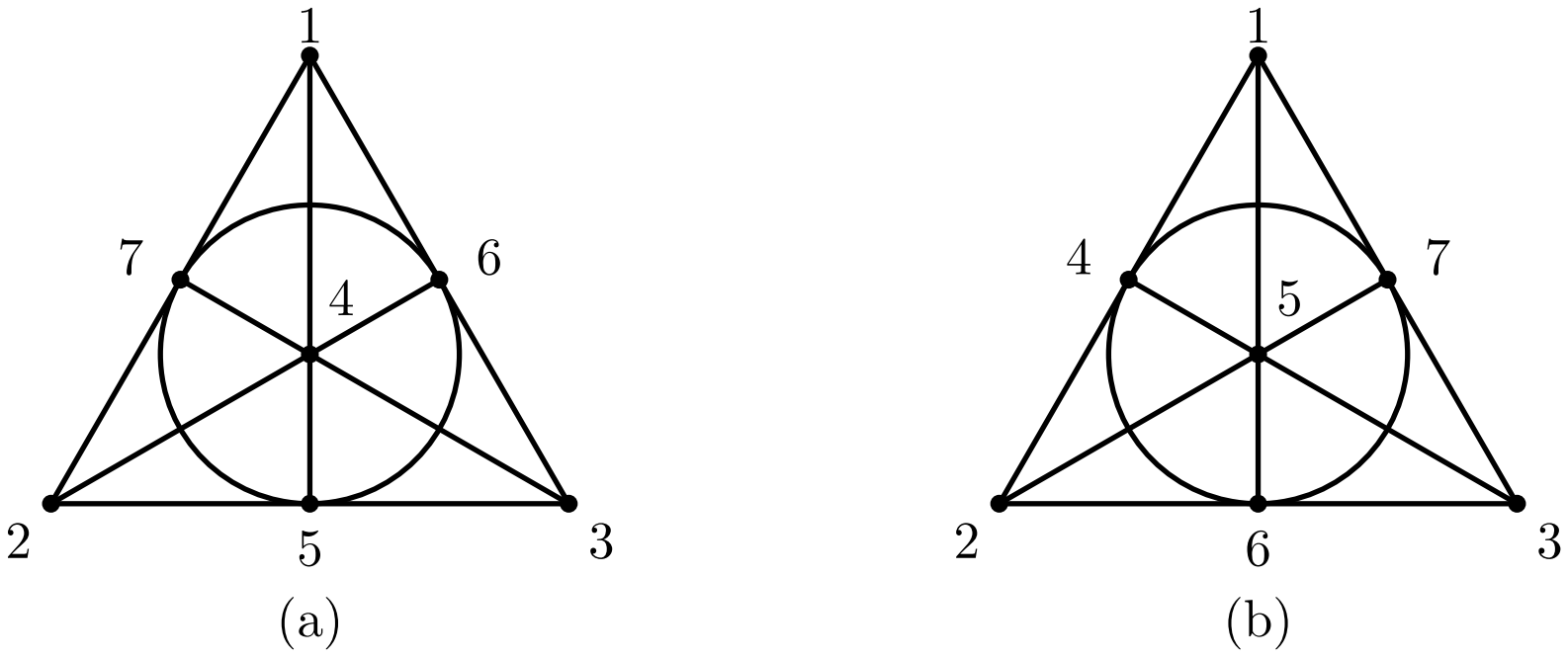
\captionof{figure}{Lines in ${\mathcal P}$ and ${\mathcal P}'$ for $k=4$.}\label{fano}
\end{center}

\begin{prop}\label{prop3}
The following two conditions are equivalent:
\begin{enumerate}
\item[{\rm(1)}] no line of ${\mathcal P}$ is a line of ${\mathcal P}'$;
\item[{\rm(2)}] ${\mathcal B}_0$ is the unique central block of ${\mathcal D}^*$ and every line formed by blocks of ${\mathcal D}^*$ passes through it.
\end{enumerate}
\end{prop}

\begin{proof}
$(1)\Rightarrow (2)$.
Suppose that ${\mathcal B}_{p_1},{\mathcal B}_{p_2},{\mathcal B}_{p_3}$ form a line that does not pass through ${\mathcal B}_0$.
If $\{a,b,c\}=\{1,2,3\}$ and $p_a=-p_b$, then $p_c=0$ (as ${\mathcal B}_0,{\mathcal B}_{p_a},{\mathcal B}_{-p_a}$ form a line).
Therefore,
$$p_1=\pm i,\,p_2=\pm j,\,p_3=\pm t,$$
where $i,j,t$ are mutually distinct elements of $\{1,\dots,2m-1\}$.
Since ${\mathcal D}$ contains the block $\{0,1,\dots, 2m-1\}$, at least one of the above signs is $-$.

If ${\bf e}_{\{\pm i_1,\dots,\pm i_m\}}$ is a non-zero vector of $X=\overline{S}_{k-1}$,
then $\{i_1,\dots, i_m\}$ is a block of the design ${\mathcal D}_{k-1}$.
This means that no block of ${\mathcal D}_{k-1}$ contains the triple $i,j,t$ and, consequently, 
this triple is a line in ${\mathcal P}$. It is not a line of ${\mathcal P}'$ by our assumption.
So, there is a block $\{j_1,\dots, j_m\}$ of the design ${\mathcal D}'_{k-1}$ containing $i,j,t$. 
The support of the vector 
${\bf s}_0+{\bf e}_{\{\pm j_1,\dots, \pm j_m\}}$
is a block of ${\mathcal D}$ containing $-i,-j,-t$.
Therefore, at least one of the signs of $p_1,p_2,p_3$ is $+$.

Without loss of generality we assume that
$$p_1=i,\,p_2=j,\,p_3=-t\;\mbox{ or }\;p_1=-i,\,p_2=-j,\,p_3=t.$$
Suppose that ${\mathcal B}_i,{\mathcal B}_j,{\mathcal B}_{-t}$ form a line. 
Then ${\mathcal B}_{-t}={\mathcal B}_i\triangle{\mathcal B}_j$. 
We have ${\mathcal B}_s={\mathcal B}_{-s}\triangle {\mathcal B}_0$ for every $s\in \{1,\dots,2m-1\}$ as ${\mathcal B}_0$ is a central block of ${\mathcal D}^*$.
Since 
$$(A\triangle C)\triangle (B\triangle C)=A\triangle B$$ for any sets $A,B,C$,
we obtain that 
$${\mathcal B}_{-t}={\mathcal B}_i\triangle{\mathcal B}_j=({\mathcal B}_{-i}\triangle {\mathcal B}_0)\triangle({\mathcal B}_{-j}\triangle {\mathcal B}_0)=
{\mathcal B}_{-i}\triangle {\mathcal B}_{-j}.$$
This means that ${\mathcal B}_{-i},{\mathcal B}_{-j},{\mathcal B}_{-t}$ form a line, which is impossible.
If ${\mathcal B}_{-i},{\mathcal B}_{-j},{\mathcal B}_t$ form a line, then the same arguments show that  
${\mathcal B}_i,{\mathcal B}_j,{\mathcal B}_t$ also form a line, a contradiction.

So, there is no  line formed by blocks of ${\mathcal D}^*$ which does not contain ${\mathcal B}_0$,
which gives the claim.

$(2)\Rightarrow (1)$.
Suppose that a triple $i,j,t$ is a line in both ${\mathcal P}$ and ${\mathcal P}'$.
Then for every non-zero vector ${\bf e}_B\in X\cup Y$ none of the eight triples $\pm i,\pm j,\pm t$ is contained in $B$.
Also, for every non-zero vector ${\bf e}_B\in Y$ the support of  ${\bf s}_0+{\bf e}_B$
does not contain the triple $-i,-j,-t$. 
Since this triple is not contained in the support of ${\bf s}_0$,
there is no block of ${\mathcal D}$ containing  $-i,-j,-t$. 
Therefore, ${\mathcal B}_{-i},{\mathcal B}_{-j},{\mathcal B}_{-t}$ form a line, which contradicts (2).
\end{proof}

For $k\ge 4$ we construct $k$-dimensional binary simplex codes $S_k,S'_k\subset {\mathbb F}^{4m-1}_2$
with zero intersection  as follows:
if $S_{k-1},S'_{k-1}\subset {\mathbb F}^{2m-1}_2$ are binary simplex codes of dimension $k-1$ such that $S_{k-1}\cap S'_{k-1}=0$,
then $S_k$ is  spanned by $\overline{S}_{k-1}$ and ${\bf e}_{\{0,1,\dots, 2m-1\}}$, and 
$S'_k$ is spanned by $\overline{S'}_{k-1}$ and  ${\bf e}_{\{0,-1,2,\dots, 2m-1\}}$.
Let ${\mathcal D}_k$ and ${\mathcal D}'_k$ be the symmetric $(2^k-1,2^{k-1},2^{k-2})$-designs 
whose blocks are the supports of non-zero vectors of $S_k$ and $S'_k$, respectively. 
For every $i\in \{1,\dots,2m-1\}$ the triple $0,i,-i$ corresponds to a line formed by blocks of ${\mathcal D}^*_k$ as well as 
a line formed by blocks of ${\mathcal D}'^*_k$. 
We now use $S_k$ and $S'_k$ to construct a symmetric $(2^{k+1}-1,2^k,2^{k-1})$-design ${\mathcal D}_{k+1}$ whose blocks  
are the supports of vectors belonging to the disjoint union of a $(k+1)$-dimensional binary simplex code with a hyperplane removed 
and the set of all non-zero vectors of a hyperplane in another binary simplex code of dimension $k+1$.
The dual design contains a central block by Proposition \ref{prop2}.
Proposition \ref{prop3} shows that there is a line formed by blocks of  ${\mathcal D}^*_{k+1}$ which does not pass  through 
this central block. 

\begin{prob}{\rm
Is it possible to construct $S_k$ and $S'_k$ such that 
the lines formed by blocks of ${\mathcal D}^*_k$ and 
the lines formed by blocks of ${\mathcal D}'^*_k$ correspond to different triples of indices?
}\end{prob}

\end{document}